\documentclass[11pt,reqno]{amsart}

\usepackage[T1]{fontenc}
\usepackage{lmodern}
\usepackage{microtype}
\usepackage{amsmath,amssymb,amsthm,mathtools}
\usepackage{enumitem}
\usepackage{amscd}
\usepackage{graphicx}
\newcommand{\mapsdown}{\mathord{\rotatebox[origin=c]{-90}{$\longmapsto$}}}
\usepackage{mathdots}
\newcommand{\bigzero}{\mbox{\Large$0$}}

\numberwithin{equation}{section}
\newtheorem{theorem}{Theorem}[section]
\newtheorem*{theoremA}{Theorem A}
\newtheorem*{theoremB}{Theorem B}

\newtheorem{lemma}[theorem]{Lemma}
\newtheorem{corollary}[theorem]{Corollary}
\theoremstyle{definition}
\newtheorem{definition}[theorem]{Definition}
\newtheorem{example}[theorem]{Example}
\newtheorem{remark}[theorem]{Remark}

\newcommand{\F}{\mathbb{F}}
\newcommand{\Pp}{\mathbb{P}}
\DeclareMathOperator{\Jac}{Jac}
\DeclareMathOperator{\ord}{ord}
\DeclareMathOperator{\Aut}{Aut}

\DeclareMathOperator{\divisor}{div}
\DeclareMathOperator{\Gal}{Gal}
\DeclareMathOperator{\Spec}{Spec}

\title[Superspecial hyperelliptic curves in families]
{Congruence Conditions and Characteristic Bounds for Superspecial Hyperelliptic Curves in a One-Parameter Family}

\author{Youhei Morita}
\address{Graduate School of Information Science and Technology, The University of Osaka, 1-5 Yamadaoka, Suita, Osaka 565-0871, Japan}
\email{morita.youhei@ist.osaka-u.ac.jp}


\begin{document}
\raggedbottom

\begin{abstract}
Let $r\ge3$ be an integer, and let $p>2$ be a prime not dividing $r$.
We study superspecial hyperelliptic curves in the one-parameter family over $\overline{\F}_p$ defined by $y^2=(x^r-1)(x^r-\lambda)$, where $\lambda\ne0,1$.
We prove that if a curve in this family is superspecial, then $p$ is congruent to $1$ or $-1$ modulo $2r$.
For $\lambda=-1$, the curve is superspecial if and only if $p\equiv-1\pmod{2r}$.
For $\lambda\ne-1$, we give explicit lower bounds on $p$ for both congruence classes, and these bounds are quadratic in $r$.
As a consequence of the congruence condition, we prove one part of a conjecture of Ohashi and Kudo on superspecial hyperelliptic curves of genus four.
The congruence condition comes from the action of the Frobenius morphism on the points corresponding to the two points at infinity on a model over $\F_{p^2}$ that is a maximal curve, and the lower bounds come from a three-term recurrence for the entries of the Cartier--Manin matrix and from a tridiagonal determinant attached to this recurrence.
\end{abstract}

\maketitle
\setcounter{tocdepth}{2}
\tableofcontents

\section{Introduction}\label{sec:intro}

In our previous work~\cite{Morita2026}, we studied the family of hyperelliptic curves of genus three given by
\[
 C_{4,\lambda}:\quad y^2=(x^4-1)(x^4-\lambda),\qquad
 \lambda\in\overline{\F}_p\setminus\{0,1\},
\]
where $p$ is assumed to be an odd prime.
We showed that $C_{4,\lambda}$ is superspecial if and only if $\lambda$ is a common root of two hypergeometric polynomials $\Phi_p(\lambda)$ and $G_p(\lambda)$~\cite[Proposition~1.1]{Morita2026}.
Let $D_p$ be the monic greatest common divisor of $\Phi_p(\lambda)$ and $G_p(\lambda)$.
We proved that $D_p$ is squarefree and that every irreducible factor of $D_p$ over $\F_p$ has degree at most two~\cite[Theorem~1.2(1)]{Morita2026}.
We also proved that the existence of a superspecial hyperelliptic curve in this family requires $p\equiv\pm1\pmod8$~\cite[Proposition~3.2]{Morita2026}.
This congruence condition is not sufficient: the family contains superspecial hyperelliptic curves in characteristic $17$ but contains no superspecial hyperelliptic curve in characteristic $113$~\cite[Appendix~A, Table~1]{Morita2026} (see also Example~\ref{ex:r4}).

These results led us to study the family obtained by replacing the exponent $4$ by an integer $r\ge3$.
Our aim is to restrict the primes $p$ for which this family contains a superspecial hyperelliptic curve, by a congruence condition on $p$ and a lower bound on $p$ in terms of $r$, without determining, for each prime, the values of $\lambda$ for which $C_{r,\lambda}$ is superspecial.

Let $p>2$ be a prime, and let $k=\overline{\F}_p$.
Let $r\ge3$ be an integer with $p\nmid r$.
For $\lambda\in k\setminus\{0,1\}$, let $C_{r,\lambda}$ be the smooth projective curve over $k$ with affine equation
\begin{equation}\label{eq:family}
 y^2=f_\lambda(x)=(x^r-1)(x^r-\lambda).
\end{equation}
The curve $C_{r,\lambda}$ is hyperelliptic of genus $r-1$ (Section~\ref{sec:hyperelliptic}).
Let
\[
 S_{r,p}=\{\lambda\in k\setminus\{0,1\}:C_{r,\lambda}\text{ is superspecial}\}.
\]
Ohashi and Kudo studied the Cartier--Manin matrices of this family and treated the case $r=5$ in detail~\cite[Sections~2.1 and~3.3]{OhashiKudo2024}.
For $r=6$ and $p\ge11$, they gave coefficient conditions for superspeciality~\cite[Proposition~4.11]{OhashiKudo2026}.

The number of superspecial hyperelliptic curves has been studied for small genus.
For genus two, Ibukiyama, Katsura, and Oort expressed this number by class numbers~\cite{IbukiyamaKatsuraOort1986}.
For genus three and higher, this number is not known for every prime, and Kudo and Harashita gave an algorithm that enumerates the superspecial hyperelliptic curves of genus four for one prime at a time~\cite{KudoHarashita2018}.

In contrast, our paper fixes neither the genus nor the prime, and studies the family~\eqref{eq:family} for every $r\ge3$ and every prime $p$ not dividing $r$.

Our first main result is the following congruence condition.

\begin{theoremA}
Let $r\ge3$ be an integer, and let $p>2$ be a prime with $p\nmid r$.
If $S_{r,p}\ne\varnothing$, then
\[
 p\equiv\pm1\pmod{2r}.
\]
\end{theoremA}

Theorem A generalizes the condition $p\equiv\pm1\pmod8$ for $r=4$~\cite[Proposition~3.2]{Morita2026}.
For odd $r$, the condition is equivalent to $p\equiv\pm1\pmod r$.
For even $r$, the condition modulo $2r$ is strictly stronger than the condition modulo $r$.

As a consequence of Theorem A, if $p\equiv3,7\pmod{10}$, then there is no superspecial hyperelliptic curve of genus four whose automorphism group contains the dihedral group of order twenty, because every such curve is isomorphic to a curve $C_{5,\lambda}$ in the family (Corollary~\ref{cor:dihedral}).
This proves Conjecture~1(3) of Ohashi and Kudo~\cite{OhashiKudo2024}.

Ekedahl proved that a superspecial hyperelliptic curve of genus $g$ in characteristic $p$ satisfies $p\ge2g+1$~\cite[Theorem~1.1]{Ekedahl1987}.
For our family, Ekedahl's bound becomes $p\ge2r-1$.
This bound is attained by $C_{r,-1}$ when $p=2r-1$ (Corollary~\ref{cor:small-classes}).

For $\lambda\ne-1$, our second main result shows that $p$ must be at least of order $r^2$.

\begin{theoremB}
Let $r\ge3$ be an integer, and let $p$ be a prime such that $p\equiv\pm1\pmod{2r}$.
Define
\[
 B_1(r)=\begin{cases}
 r(r-1)+1,&r\text{ odd},\\
 r^2+1,&r\text{ even},
 \end{cases}\qquad
 B_{-1}(r)=\begin{cases}
 r(r+1)-1,&r\text{ odd},\\
 r(r+2)-1,&r\text{ even}.
 \end{cases}
\]
If $S_{r,p}\setminus\{-1\}\ne\varnothing$, then $p\ge B_1(r)$ for $p\equiv1\pmod{2r}$ and $p\ge B_{-1}(r)$ for $p\equiv-1\pmod{2r}$.
\end{theoremB}

Under the hypotheses of Theorem B, let $s$ be the positive integer with $p=rs\pm1$.
If some $\lambda\in S_{r,p}\setminus\{-1\}$ satisfies $\lambda^s=1$, then the lower bound improves to $p\ge B_{\pm1}(r)+2r$, where the sign agrees with the sign in $p=rs\pm1$ (Corollary~\ref{cor:root-unity-bound}).
The bounds $B_1(3)$, $B_{-1}(3)$, and $B_1(4)$ are attained, and the bound $B_{-1}(4)$ is not attained; see Examples~\ref{ex:r3}, \ref{ex:r4}, and~\ref{ex:negative-even}.

The proofs of Theorems A and B proceed as follows.

For Theorem A, we first show that the divisor class $[I_--I_+]$ has order $r$, where $I_\pm$ are the two points at infinity of $C_{r,\lambda}$.
If $C_{r,\lambda}$ is superspecial, then $C_{r,\lambda}$ has a model $M$ over $\F_{p^2}$ for which the Frobenius morphism $F_{\Jac(M)}$ of the Jacobian equals $[-p]$, and $M$ is maximal.
We show that the Frobenius morphism $F_M$ either fixes or exchanges the two points of $M_k$ corresponding to $I_+$ and $I_-$.
Applying $F_{\Jac(M)}=[-p]$ to the class $[I_+-W]$ for an $\F_{p^2}$-rational Weierstrass point $W$, we obtain $r\mid(p+1)/2$ in the first case and $r\mid(p-1)/2$ in the second.

For Theorem B, we express superspeciality as the vanishing of $r-1$ coefficients $H_j(\lambda)$ of $\bigl((z-1)(z-\lambda)\bigr)^{(p-1)/2}$ whose indices $j$ form an arithmetic progression with common difference $s$.
These coefficients satisfy a three-term recurrence.
Each pair of zeros at distance $s$ produces a root of the determinant of a tridiagonal matrix.
This determinant is a polynomial of degree at most $s-1$ in an auxiliary variable $t$, and the roots obtained from different pairs are distinct.
Counting roots gives the bounds.

This paper is organized as follows.
Section~\ref{sec:prelim} recalls the basic properties of the family, of maximal curves, and of the Cartier operator.
Section~\ref{sec:congruence} proves Theorem A and its consequences.
Section~\ref{sec:cartier} expresses superspeciality by the vanishing of coefficients and proves Theorem B.
Section~\ref{sec:examples} gives examples.

\section{Preliminaries}\label{sec:prelim}

Throughout this paper, we assume that $p$ is an odd prime.
Let $k=\overline{\F}_p$.
In this paper, a curve over a subfield $K$ of $k$ means a smooth, projective, and geometrically irreducible scheme over $K$ of Krull dimension one.
For a scheme $X$ over a subfield $K$ of $k$, we denote by $X_k$ the base change $X\times_{\Spec K}\Spec k$ of $X$ to $k$.
For a curve $C$ over a subfield $K$ of $k$, let $\Jac(C)$ be the Jacobian of $C$; the Jacobian $\Jac(C)$ is an abelian variety over $K$.
We denote linear equivalence by $\sim$.
We denote the class of a divisor $D$ of degree zero on $C_k$ by $[D]$, and we identify $[D]$ with the corresponding point of $\Jac(C)(k)$.
For an integer $m$, let $[m]$ be multiplication by $m$ on the Jacobian of a curve.

\subsection{The one-parameter family of hyperelliptic curves}\label{sec:hyperelliptic}

A curve $C/k$ of genus $g\ge2$ is called hyperelliptic if $C$ admits a morphism $C\to\Pp^1_k$ of degree two.

Let $r\ge3$ with $p\nmid r$ and $\lambda\in k\setminus\{0,1\}$, and let $\pi:C_{r,\lambda}\to\Pp^1_k$ be the morphism induced by $x$.
Since $p\nmid r$ and $\lambda\ne0,1$, the polynomial $f_\lambda$ has $2r$ distinct roots.
Hence the coordinate ring $k[x]\oplus k[x]y$ of the affine scheme $\Spec k[x,y]/(y^2-f_\lambda(x))$ is the integral closure of $k[x]$ in $k(x,y)$.
We refer to this affine scheme as the affine curve $y^2=f_\lambda(x)$, and we identify this affine curve with the open subscheme $C_{r,\lambda}\setminus\pi^{-1}(\infty)$ of $C_{r,\lambda}$.

Let $v=x^{-1}$ and $w=x^{-r}y$.
Dividing~\eqref{eq:family} by $x^{2r}$ gives
\begin{equation}\label{eq:model-at-infinity}
 w^2=(1-v^r)(1-\lambda v^r).
\end{equation}
Hence $\pi^{-1}(\infty)$ consists of the two points $I_\pm$ given by $(v,w)=(0,\pm1)$, and $v$ is a local parameter at $I_\pm$.

The morphism $\pi$ has degree two, and the ramification points of $\pi$ are the $2r$ points $(\alpha,0)$ with $f_\lambda(\alpha)=0$.
Since $p>2$, the Riemann--Hurwitz formula~\cite[Chapter~IV, Corollary~2.4]{Hartshorne1977} gives $2g-2=-4+2r$.
Therefore $C_{r,\lambda}$ is a hyperelliptic curve of genus $g=r-1\ge2$.

\subsection{The hyperelliptic involution and Weierstrass points}\label{sec:involution}

Let $C/k$ be a hyperelliptic curve of genus $g\ge2$, and let $\pi:C\to\Pp^1_k$ be a morphism of degree two.
Let $x$ be the rational function on $C$ given by $\pi$; then $C$ has an equation $y^2=f(x)$ with $f\in k[x]$ squarefree.
On the affine curve $y^2=f(x)$, the morphism $\pi$ is given by $(x,y)\mapsto x$.
The map $\iota:(x,y)\mapsto(x,-y)$ extends to an automorphism of $C$ with $\pi\circ\iota=\pi$.
For each point $P$ of $C$, the fiber $\pi^{-1}(\pi(P))$ is either $\{P,\iota(P)\}$ with $\iota(P)\ne P$, or the single point $P$, at which $\pi$ is ramified.
In other words, $\iota$ exchanges the two points of each unramified fiber of $\pi$ and fixes exactly the ramification points of $\pi$.
The linear system $g^1_2$ of $C$, that is, the linear system of degree two and dimension one, is unique~\cite[Chapter~IV, Proposition~5.3]{Hartshorne1977}, so all morphisms $C\to\Pp^1_k$ of degree two have the same fibers.
Hence $\iota$ does not depend on the choice of $\pi$.
The involution $\iota$ is called the hyperelliptic involution.
For every $\varphi\in\Aut_k(C)$, the morphism $\pi\circ\varphi$ also has degree two, so $\varphi$ maps fibers of $\pi$ to fibers of $\pi$; hence $\varphi\circ\iota=\iota\circ\varphi$, and $\iota$ is central in $\Aut_k(C)$.
By the Riemann--Hurwitz formula, the hyperelliptic involution $\iota$ has $2g+2$ fixed points~\cite[Proposition~6.2.3]{Stichtenoth2009}; these fixed points are called the Weierstrass points of $C$.

Let $C_0$ be a curve over a subfield $K\subseteq k$ with $(C_0)_k=C$.
The canonical sheaf of $C_0$ is defined over $K$, so the canonical morphism of $C_0$ is defined over $K$.
After base change to $k$, the canonical morphism has degree two onto its image~\cite[Chapter~IV, Proposition~5.3]{Hartshorne1977}.
Since $p$ is assumed to be odd, $C_0$ has a unique nontrivial automorphism over this image, and this automorphism is $\iota$.
Hence $\iota$ is defined over $K$.

For every $P\in C(k)$ and every Weierstrass point $W$, the divisors $P+\iota(P)$ and $2W$ are fibers of the same morphism to $\Pp^1_k$, so
\begin{equation}\label{eq:hyp-fiber}
 P+\iota(P)\sim2W.
\end{equation}
Let $W,W'$ be distinct Weierstrass points.
Since $\iota(W)=W\ne W'$, the divisor $W+W'$ is not a fiber of the morphism $C\to\Pp^1_k$ of degree two.
Suppose that an effective divisor $D\ne W+W'$ satisfies $D\sim W+W'$, and let $u$ be a rational function with $\divisor(u)=D-W-W'$.
The divisor of poles of $u$ is at most $W+W'$, and $u$ is not constant since $D\ne W+W'$.
Since $C$ is not rational, $u$ does not have degree one, so $u$ defines a morphism $C\to\Pp^1_k$ of degree two whose fiber over $\infty$ is $W+W'$.
This contradicts the uniqueness of the $g^1_2$.
Therefore
\begin{equation}\label{eq:WW-rigid}
 D\ge0\ \text{and}\ D\sim W+W'\quad\Longrightarrow\quad D=W+W'.
\end{equation}

\subsection{Superspecial hyperelliptic curves and maximal curves}\label{sec:frobenius}

\begin{definition}\label{def:superspecial}
A curve $C/k$ of genus $g\ge1$ is called \emph{superspecial} if $\Jac(C)$ is isomorphic over $k$, as an abelian variety, to a product of $g$ supersingular elliptic curves.
\end{definition}

Let $q=p^2$.
For a curve $M/\F_q$, let $F_M:M\to M$ and $F_{\Jac(M)}:\Jac(M)\to\Jac(M)$ denote the $q$-power Frobenius morphisms relative to $\F_q$; we use the same symbols after base change to $k$.
A point $P\in M(k)$ lies in $M(\F_q)$ if and only if $F_M(P)=P$.
Since the morphism $\delta:M\times M\to\Jac(M)$, $(P,P')\mapsto[P-P']$, is defined over $\F_q$, the following diagram on the left commutes; the diagram on the right shows the images of a point $(P,P')$:
\[
 \begin{CD}
  M\times M @>{\delta}>> \Jac(M)\\
  @V{F_M\times F_M}VV @VV{F_{\Jac(M)}}V\\
  M\times M @>{\delta}>> \Jac(M)
 \end{CD}
 \qquad\qquad
 \begin{array}{ccc}
  (P,P') & \longmapsto & [P-P']\\[6pt]
  \mapsdown & & \mapsdown\\[6pt]
  \bigl(F_M(P),F_M(P')\bigr) & \longmapsto & [F_M(P)-F_M(P')]
 \end{array}
\]
That is,
\begin{equation}\label{eq:frob-difference}
 F_{\Jac(M)}([P-P'])=[F_M(P)-F_M(P')].
\end{equation}

\begin{lemma}\label{lem:weierstrass-rational}
Let $M/\F_q$ be a hyperelliptic curve of genus $g\ge2$ with $F_{\Jac(M)}=[\pm p]$ for one of the two signs.
Then every Weierstrass point of $M$ is $\F_q$-rational, and the quotient $M/\langle\iota\rangle$ is isomorphic to $\Pp^1_{\F_q}$.
\end{lemma}

\begin{proof}
By Section~\ref{sec:involution} with $K=\F_q$ and $C_0=M$, the hyperelliptic involution $\iota$ is defined over $\F_q$.
Hence $F_M\circ\iota=\iota\circ F_M$, so $F_M$ maps each fixed point of $\iota$ to a fixed point of $\iota$; that is, $F_M$ permutes the Weierstrass points.
Let $W\ne W'$ be Weierstrass points.
By~\eqref{eq:hyp-fiber}, $2[W-W']=0$; since $p$ is assumed to be odd,~\eqref{eq:frob-difference} gives
\[
 [F_M(W)-F_M(W')]=\pm p[W-W']=[W-W'].
\]
Since $F_M(W')$ is a Weierstrass point, $2F_M(W')\sim2W'$, and adding these two relations gives $F_M(W)+F_M(W')\sim W+W'$.
By~\eqref{eq:WW-rigid}, $\{F_M(W),F_M(W')\}=\{W,W'\}$.
Since there are at least three Weierstrass points, intersecting the pairs $\{W,W'\}$ and $\{W,W''\}$ for a third Weierstrass point $W''$ shows that $F_M(W)=W$.
Hence every Weierstrass point of $M$ is $\F_q$-rational.
The quotient $M/\langle\iota\rangle$ is a curve of genus zero over $\F_q$, and the image of $W$ in this quotient is an $\F_q$-rational point.
Therefore $M/\langle\iota\rangle$ is isomorphic to $\Pp^1_{\F_q}$.
\end{proof}

By the Hasse--Weil theorem, every curve $M/\F_q$ of genus $g$ satisfies $\#M(\F_q)\le q+1+2g\sqrt q=q+1+2gp$~\cite[Theorem~5.2.3]{Stichtenoth2009}.
We consider the curves over $\F_q$ that attain this upper bound, and we relate these curves to curves over $k$ by models.

\begin{definition}\label{def:maximal}
A curve $M/\F_q$ of genus $g$ is called \emph{maximal} if $\#M(\F_q)=q+1+2gp$.
\end{definition}

\begin{definition}\label{def:model}
For a curve $C/k$, a curve $M/\F_q$ with $M_k\simeq C$ is called a \emph{model} of $C$ over $\F_q$.
\end{definition}

\begin{lemma}\label{lem:maximal-model}
Every superspecial hyperelliptic curve $C/k$ of genus $g\ge2$ has a model $M/\F_q$ with $F_{\Jac(M)}=[-p]$, and $M$ is maximal.
\end{lemma}

\begin{proof}
By Ekedahl~\cite[p.~166, Remark~b)]{Ekedahl1987}, $C$ has a model $M_1/\F_q$ such that $F_{\Jac(M_1)}=[\pm p]$ for one of the two signs; below, $\mp$ denotes the opposite sign.
By Lemma~\ref{lem:weierstrass-rational}, the quotient $M_1/\langle\iota\rangle$ is isomorphic to $\Pp^1_{\F_q}$; we choose a coordinate $x$ on $\Pp^1_{\F_q}$.
Since $p$ is assumed to be odd, completing the square and removing square factors show that $\F_q(M_1)=\F_q(x,y)$ with $y^2=f(x)$ for a squarefree $f\in\F_q[x]$.
Let $\eta\in\F_q^\times$ be a nonsquare, and let $M_2$ be the quadratic twist $y^2=\eta f(x)$ of $M_1$.

We choose $\beta\in\F_{q^2}$ with $\beta^2=\eta$.
Then $\psi:(M_2)_k\to(M_1)_k$, $(x,y)\mapsto(x,y/\beta)$, is an isomorphism; in particular, $(M_2)_k\simeq(M_1)_k\simeq C$, so $M_2$ is also a model of $C$.
Since $\eta$ is a nonsquare in $\F_q$, we have $\beta^q=\eta^{(q-1)/2}\beta=-\beta$.
For a point $(x,y)$ of $(M_2)_k$, we have
\[
 \iota\bigl(F_{M_1}(x,y/\beta)\bigr)=\iota(x^q,y^q/\beta^q)=\iota(x^q,-y^q/\beta)=(x^q,y^q/\beta).
\]
By this equality, the following diagram on the left commutes; the diagram on the right shows the images of a point $(x,y)$:
\[
 \begin{CD}
  (M_2)_k @>{F_{M_2}}>> (M_2)_k\\
  @V{\psi}VV @VV{\psi}V\\
  (M_1)_k @>{\iota\circ F_{M_1}}>> (M_1)_k
 \end{CD}
 \qquad\qquad
 \begin{array}{ccc}
  (x,y) & \longmapsto & (x^q,y^q)\\[6pt]
  \mapsdown & & \mapsdown\\[6pt]
  (x,y/\beta) & \longmapsto & (x^q,y^q/\beta)
 \end{array}
\]
That is,
\begin{equation}\label{eq:twist-frobenius}
 \iota\circ F_{M_1}\circ\psi=\psi\circ F_{M_2}.
\end{equation}
By~\eqref{eq:hyp-fiber}, we have $\iota(P)-\iota(P')\sim(2W-P)-(2W-P')=P'-P$, so $[\iota(P)-\iota(P')]=-[P-P']$.
Since the classes $[P-P']$ generate $\Jac(M_1)(k)$, the automorphism of $\Jac(M_1)_k$ induced by $\iota$ is $[-1]$.
Let $\psi_*:\Jac(M_2)_k\to\Jac(M_1)_k$ be the isomorphism of abelian varieties induced by $\psi$.
By~\eqref{eq:frob-difference} and~\eqref{eq:twist-frobenius},
\[
 \psi_*\circ F_{\Jac(M_2)}=[-1]\circ F_{\Jac(M_1)}\circ\psi_*=[\mp p]\circ\psi_*.
\]
Since $\psi_*$ is a morphism of abelian varieties with $\psi_*(0)=0$, the morphism $\psi_*$ is a homomorphism~\cite[Section~4, Corollary~1]{Mumford1970}.
Hence $[\mp p]\circ\psi_*=\psi_*\circ[\mp p]$, and therefore $F_{\Jac(M_2)}=[\mp p]$.

Since $F_{\Jac(M_1)}=[\pm p]$ and $F_{\Jac(M_2)}=[\mp p]$, the Frobenius morphism of the Jacobian equals $[-p]$ for exactly one of $M_1$ and $M_2$; we denote this curve by $M$.
Then $M$ is a model of $C$, and $M$ is maximal by~\cite[Lemma~2.1]{KazemifardNaghipourTafazolian2013}.
\end{proof}

\subsection{The Cartier operator and the Cartier--Manin matrix}

Let $C/k$ be the curve $y^2=f(x)$ with $f$ squarefree of degree $2g+2$, $g\ge1$.
The differentials $\omega_j=x^{j-1}dx/y$ ($1\le j\le g$) form a basis of $H^0(C,\Omega^1_C)$.
Let $\Omega_{k(C)}$ be the space of rational differential forms on $C$.
The Cartier operator $\mathcal C:\Omega_{k(C)}\to\Omega_{k(C)}$ is $p^{-1}$-linear, that is, $\mathcal C$ is additive and satisfies $\mathcal C(u^p\omega)=u\,\mathcal C(\omega)$; moreover, $\mathcal C(x^{a}dx)=x^{(a+1)/p-1}dx$ if $p\mid a+1$, and $0$ otherwise.
The Cartier operator $\mathcal C$ maps $H^0(C,\Omega^1_C)$ to $H^0(C,\Omega^1_C)$.
Let $n=(p-1)/2$, and let $c_b\in k$ be the coefficients of $f(x)^n=\sum_bc_bx^b$, so that $c_b=0$ outside $0\le b\le(g+1)(p-1)$.
Since $\omega_j=y^{-p}\sum_bc_bx^{b+j-1}dx$, we obtain
\[
 \mathcal C(\omega_j)=\sum_{i=1}^gc_{pi-j}^{1/p}\,\omega_i,
\]
where $i=(b+j)/p$.
Here $b+j\ge1$ and $p\mid b+j$ give $i\ge1$, and $b+j\le(g+1)(p-1)+g<(g+1)p$ gives $i\le g$.
The matrix
\[
 (c_{pi-j})_{1\le i,j\le g}=
 \begin{pmatrix}
  c_{p-1} & c_{p-2} & \cdots & c_{p-g}\\
  c_{2p-1} & c_{2p-2} & \cdots & c_{2p-g}\\
  \vdots & \vdots & & \vdots\\
  c_{gp-1} & c_{gp-2} & \cdots & c_{gp-g}
 \end{pmatrix}
\]
is called the Cartier--Manin matrix of $C$; for the conventions, see~\cite{AchterHowe2019,Yui1978}.
The following equivalences hold:
\begin{equation}\label{eq:criterion}
 C\text{ is superspecial}\quad\Longleftrightarrow\quad\mathcal C=0\text{ on }H^0(C,\Omega^1_C)\quad\Longleftrightarrow\quad c_{pi-j}=0\quad(1\le i,j\le g).
\end{equation}
The first equivalence is~\cite[Theorem~4.1]{Nygaard1981}.
The second equivalence holds because the matrix of $\mathcal C$ in the basis $(\omega_j)$ is obtained from the Cartier--Manin matrix by taking $p$th roots of the entries.

\section{Congruence conditions for superspeciality}\label{sec:congruence}

\subsection{Divisor classes at infinity}\label{sec:torsion}

Let $r\ge3$ with $p\nmid r$, and let $\lambda\in k\setminus\{0,1\}$.
The hyperelliptic involution of $C_{r,\lambda}$ is $(x,y)\mapsto(x,-y)$; this involution sends $w$ to $-w$ and hence exchanges $I_+$ and $I_-$.
For a primitive $r$th root of unity $\zeta_r\in k$, let $\rho$ be the automorphism $(x,y)\mapsto(\zeta_rx,y)$ of $C_{r,\lambda}$.

\begin{lemma}\label{lem:torsion-order}
The class $[I_--I_+]$ has order $r$ in $\Jac(C_{r,\lambda})$.
\end{lemma}

\begin{proof}
We show that $r[I_--I_+]=0$ and that $m[I_--I_+]\ne0$ for every integer $m$ with $1\le m<r$.

First, we show that $r[I_--I_+]=0$.
Let $h_\pm=2x^r-(1+\lambda)\pm2y$.
The defining equation gives
\[
 h_+h_-=\bigl(2x^r-(1+\lambda)\bigr)^2-4(x^r-1)(x^r-\lambda)=(1-\lambda)^2\ne0,
\]
so $h_\pm$ are units on the affine curve.
At infinity, $h_\pm=v^{-r}\bigl(2-(1+\lambda)v^r\pm2w\bigr)$, and the factor in parentheses for $h_+$ takes the value $4$ at $I_+$, and the factor for $h_-$ takes the value $4$ at $I_-$.
Since $v$ is a local parameter, $\ord_{I_+}(h_+)=\ord_{I_-}(h_-)=-r$, and the constancy of $h_+h_-$ gives $\ord_{I_-}(h_+)=r$.
Hence $\divisor(h_+)=r(I_--I_+)$, that is, $r[I_--I_+]=0$.

Next, suppose that $m[I_--I_+]=0$ for some integer $m$ with $1\le m<r$, and let $h$ be a rational function with $\divisor(h)=m(I_--I_+)$.
Since $h$ has no poles on the affine curve, $h$ belongs to the coordinate ring $k[x]\oplus k[x]y$ (Section~\ref{sec:hyperelliptic}), so $h=a(x)+b(x)y$ with $a,b\in k[x]$.
As $\iota$ exchanges $I_+$ and $I_-$, we have $\ord_{I_+}(h)=-m$ and $\ord_{I_+}(h\circ\iota)=\ord_{I_-}(h)=m$.
These orders are distinct, so $b(x)y=(h-h\circ\iota)/2$ is nonzero and has order $-m$ at $I_+$.
However, $x=v^{-1}$ and $y=v^{-r}w$ with $w(I_+)=1$, so $\ord_{I_+}(b(x)y)=-\deg b-r\le-r$.
Therefore $-m\le-r$, that is, $m\ge r$, which contradicts $m<r$.
Hence $m[I_--I_+]\ne0$ for every integer $m$ with $1\le m<r$.

Since $r[I_--I_+]=0$, the smallest positive integer $m$ with $m[I_--I_+]=0$ is $r$.
Thus $[I_--I_+]$ has order $r$.
\end{proof}

\subsection{Automorphisms defined over $\F_q$}\label{sec:rationality}

\begin{lemma}\label{lem:rational-automorphisms}
Let $M/\F_q$ be a hyperelliptic curve of genus $g\ge2$ with $F_{\Jac(M)}=[-p]$.
Then every automorphism of $M_k$ is defined over $\F_q$.
\end{lemma}

\begin{proof}
Let $\varphi\in\Aut_k(M_k)$, and let $W$ be a Weierstrass point.
Then $\varphi(W)$ is also a Weierstrass point, and by Lemma~\ref{lem:weierstrass-rational}, the points $W$ and $\varphi(W)$ are $\F_q$-rational.
For a point $P_0$ of $M_k$, let $\theta_{P_0}:M_k\to\Jac(M)_k$ be the morphism $P\mapsto[P-P_0]$, and let $\varphi_*$ be the automorphism of $\Jac(M)_k$ induced by $\varphi$.
The definition of $\varphi_*$ gives
\[
 \varphi_*\circ \theta_W=\theta_{\varphi(W)}\circ\varphi.
\]
Since $F_M$ fixes $W$ and $\varphi(W)$,~\eqref{eq:frob-difference} and $F_{\Jac(M)}=[-p]$ give
\[
 [-p]\circ \theta_W=\theta_W\circ F_M,\qquad [-p]\circ \theta_{\varphi(W)}=\theta_{\varphi(W)}\circ F_M.
\]
By these equalities, the following two diagrams commute:
\[
 \begin{CD}
  M_k @>{\varphi}>> M_k @>{F_M}>> M_k\\
  @V{\theta_W}VV @V{\theta_{\varphi(W)}}VV @VV{\theta_{\varphi(W)}}V\\
  \Jac(M)_k @>{\varphi_*}>> \Jac(M)_k @>{[-p]}>> \Jac(M)_k
 \end{CD}
\]
On points, this diagram reads
\[
 \begin{array}{ccccc}
  P & \longmapsto & \varphi(P) & \longmapsto & F_M\bigl(\varphi(P)\bigr)\\[6pt]
  \mapsdown & & \mapsdown & & \mapsdown\\[6pt]
  [P-W] & \longmapsto & [\varphi(P)-\varphi(W)] & \longmapsto & \bigl[F_M\bigl(\varphi(P)\bigr)-\varphi(W)\bigr]
 \end{array}
\]
and
\[
 \begin{CD}
  M_k @>{F_M}>> M_k @>{\varphi}>> M_k\\
  @V{\theta_W}VV @V{\theta_W}VV @VV{\theta_{\varphi(W)}}V\\
  \Jac(M)_k @>{[-p]}>> \Jac(M)_k @>{\varphi_*}>> \Jac(M)_k
 \end{CD}
\]
On points, this diagram reads
\[
 \begin{array}{ccccc}
  P & \longmapsto & F_M(P) & \longmapsto & \varphi\bigl(F_M(P)\bigr)\\[6pt]
  \mapsdown & & \mapsdown & & \mapsdown\\[6pt]
  [P-W] & \longmapsto & [F_M(P)-W] & \longmapsto & \bigl[\varphi\bigl(F_M(P)\bigr)-\varphi(W)\bigr]
 \end{array}
\]
The bottom rows of the two diagrams have the same composite, since $\varphi_*$ commutes with $[-p]$.
Hence the lower right entries of the two diagrams on points are equal:
\[
 \bigl[F_M\bigl(\varphi(P)\bigr)-\varphi(W)\bigr]=\bigl[\varphi\bigl(F_M(P)\bigr)-\varphi(W)\bigr]
\]
for every point $P$ of $M_k$.
Therefore $F_M(\varphi(P))\sim\varphi(F_M(P))$.
Since $M_k$ is not isomorphic to $\Pp^1_k$, two linearly equivalent points of $M_k$ are equal.
Hence $F_M\circ\varphi=\varphi\circ F_M$.
The morphism $\varphi$ has only finitely many coefficients, and $k$ is the union of the fields $\F_{q^e}$, so $\varphi$ is defined over $\F_{q^e}$ for some $e\ge1$.
Let $\Gal(\F_{q^e}/\F_q)$ be the Galois group of $\F_{q^e}$ over $\F_q$; this group is cyclic of order $e$ and is generated by the map $c\mapsto c^q$.
Let $\varphi^{(q)}$ be the automorphism obtained from $\varphi$ by raising these coefficients to the $q$th power; that is, $\varphi^{(q)}$ is the conjugate of $\varphi$ under this generator.
Then $F_M\circ\varphi=\varphi^{(q)}\circ F_M$, and $F_M$ is bijective on $M(k)$, so $\varphi^{(q)}=\varphi$.
Hence $\varphi$ is invariant under $\Gal(\F_{q^e}/\F_q)$, and therefore $\varphi$ is defined over $\F_q$ (cf.~\cite[Theorem~3.10]{GunbySmithYuan2015}).
\end{proof}

In the rest of this section, suppose that $C_{r,\lambda}$ is superspecial.
By Lemma~\ref{lem:maximal-model}, we choose a model $M/\F_q$ with $F_{\Jac(M)}=[-p]$ and a $k$-isomorphism $C_{r,\lambda}\to M_k$, through which we transport $I_\pm$, $\rho$, and $\iota$ to $M_k$.
We do not assume that~\eqref{eq:family} itself gives $M$.

\begin{lemma}\label{lem:rational-fixed-fibers}
Let $\pi_\iota:M\to Q=M/\langle\iota\rangle$ be the quotient morphism by $\iota$.
Then $Q\simeq\Pp^1_{\F_q}$, $\rho$ induces an automorphism $\bar\rho$ of $Q$ over $\F_q$, and the two fixed points $R_0,R_\infty$ of $\bar\rho$, corresponding to $x=0,\infty$, are $\F_q$-rational.
\end{lemma}

\begin{proof}
By Lemma~\ref{lem:weierstrass-rational}, $Q\simeq\Pp^1_{\F_q}$; by Lemma~\ref{lem:rational-automorphisms}, $\rho$ is defined over $\F_q$, hence so is $\bar\rho$.
By the definition of $\bar\rho$, and since $\bar\rho$ is defined over $\F_q$, we have
\[
 \pi_\iota\circ\rho=\bar\rho\circ\pi_\iota,\qquad F_Q\circ\bar\rho=\bar\rho\circ F_Q.
\]
By these equalities, the following diagram on the left commutes; the diagram on the right shows the images of a point $P$ of $M_k$, where $R=\pi_\iota(P)$:
\[
 \begin{CD}
  M_k @>{\rho}>> M_k\\
  @V{\pi_\iota}VV @VV{\pi_\iota}V\\
  Q_k @>{\bar\rho}>> Q_k\\
  @V{F_Q}VV @VV{F_Q}V\\
  Q_k @>{\bar\rho}>> Q_k
 \end{CD}
 \qquad\qquad
 \begin{array}{ccc}
  P & \longmapsto & \rho(P)\\[6pt]
  \mapsdown & & \mapsdown\\[6pt]
  R & \longmapsto & \bar\rho(R)\\[6pt]
  \mapsdown & & \mapsdown\\[6pt]
  F_Q(R) & \longmapsto & \bar\rho\bigl(F_Q(R)\bigr)=F_Q\bigl(\bar\rho(R)\bigr)
 \end{array}
\]
Over $k$, if $P=(x,y)$, then $\rho(P)=(\zeta_rx,y)$, the point $R$ has coordinate $x$, and $\bar\rho(R)$ has coordinate $\zeta_rx$; that is, $\bar\rho$ is $x\mapsto\zeta_rx$.
Hence $\bar\rho$ has exactly two fixed points, $R_0$ and $R_\infty$.
Since $F_Q$ is bijective on $Q(k)$ and commutes with $\bar\rho$, the morphism $F_Q$ permutes the two fixed points $R_0$ and $R_\infty$ of $\bar\rho$.

Suppose that $F_Q$ exchanges $R_0$ and $R_\infty$.
Then neither $R_0$ nor $R_\infty$ lies in $Q(\F_q)$, so every point $R\in Q(\F_q)$ has coordinate $x\ne0,\infty$.
Since $\bar\rho$ is defined over $\F_q$, the points $R,\bar\rho(R),\ldots,\bar\rho^{r-1}(R)$ lie in $Q(\F_q)$.
These $r$ points have coordinates $x,\zeta_rx,\ldots,\zeta_r^{r-1}x$ and are therefore distinct.
Since $\bar\rho^r$ is the identity, for $R,R'\in Q(\F_q)$ the two sets $\{R,\bar\rho(R),\ldots,\bar\rho^{r-1}(R)\}$ and $\{R',\bar\rho(R'),\ldots,\bar\rho^{r-1}(R')\}$ are either equal or disjoint.
Therefore $Q(\F_q)$ is divided into sets of $r$ points each, and $r$ divides $\#Q(\F_q)$.
For $P\in M(\F_q)$, the points $P,\rho(P),\ldots,\rho^{r-1}(P)$ lie in $M(\F_q)$, and $\pi_\iota$ maps these points to the $r$ distinct points $R,\bar\rho(R),\ldots,\bar\rho^{r-1}(R)$ with $R=\pi_\iota(P)$.
Hence the points $P,\rho(P),\ldots,\rho^{r-1}(P)$ are distinct.
Since $\rho^r$ is the identity, $M(\F_q)$ is divided into sets of $r$ points each in the same way, and $r$ divides $\#M(\F_q)$.
As $Q\simeq\Pp^1_{\F_q}$ and $M$ is maximal,
\[
 r\mid\#Q(\F_q)=q+1,\qquad r\mid\#M(\F_q)=q+1+2(r-1)p,
\]
so $r\mid2(r-1)p$.
Since $\gcd(r,(r-1)p)=1$, we obtain $r\mid2$, a contradiction.
Hence $R_0$ and $R_\infty$ are $\F_q$-rational.
\end{proof}

\subsection{Proof of Theorem A}

\begin{proof}[Proof of Theorem A]
Let $\lambda\in S_{r,p}$, so that $C_{r,\lambda}$ is superspecial, and let $M$ be the model chosen in Section~\ref{sec:rationality}.
Let $W$ be a Weierstrass point of $M$, which is $\F_q$-rational by Lemma~\ref{lem:weierstrass-rational}.
By~\eqref{eq:frob-difference} and $F_{\Jac(M)}=[-p]$,
\[
 [F_M(I_+)-W]=F_{\Jac(M)}([I_+-W])=-p[I_+-W],
 \quad\text{that is,}\quad
 pI_++F_M(I_+)\sim(p+1)W.
\]
This relation is the fundamental linear equivalence of a maximal curve; see Fuhrmann, Garcia, and Torres~\cite[Corollary~1.2 and Lemma~1.1]{FuhrmannGarciaTorres1997} and R\"uck and Stichtenoth~\cite[Lemma~1]{RuckStichtenoth1994}.
Since $p$ is assumed to be odd and $2W\sim I_++I_-$ by~\eqref{eq:hyp-fiber} with $P=I_+$,
\begin{equation}\label{eq:fundamental-infinity}
 pI_++F_M(I_+)\sim\frac{p+1}{2}(I_++I_-).
\end{equation}
With the notation of Lemma~\ref{lem:rational-fixed-fibers}, we have $\pi_\iota^{-1}(R_\infty)=\{I_+,I_-\}$, and $R_\infty$ is $\F_q$-rational.
Since $\pi_\iota$ is defined over $\F_q$, we obtain $\pi_\iota(F_M(I_+))=F_Q(R_\infty)=R_\infty$, so $F_M(I_+)\in\{I_+,I_-\}$.
Subtracting $(p+1)I_+$ from both sides of~\eqref{eq:fundamental-infinity}, we obtain
\[
 \begin{aligned}
 F_M(I_+)=I_+&:\quad 0\sim\tfrac{p+1}{2}(I_--I_+),\\
 F_M(I_+)=I_-&:\quad I_--I_+\sim\tfrac{p+1}{2}(I_--I_+).
 \end{aligned}
\]
Since $[I_--I_+]$ has order $r$ by Lemma~\ref{lem:torsion-order}, we obtain $r\mid(p+1)/2$, that is, $p\equiv-1\pmod{2r}$, in the first case, and $r\mid(p-1)/2$, that is, $p\equiv1\pmod{2r}$, in the second.
\end{proof}

\begin{corollary}\label{cor:dihedral}
Let $p$ be a prime with $p\equiv3,7\pmod{10}$.
There is no superspecial hyperelliptic curve of genus four over $k$ whose automorphism group contains the dihedral group $\mathbf D_{10}$ of order twenty.
\end{corollary}

\begin{proof}
Suppose that there is a superspecial hyperelliptic curve $C$ of genus four over $k$ whose automorphism group contains $\mathbf D_{10}$.
By Ekedahl's bound~\cite[Theorem~1.1]{Ekedahl1987}, $p\ge9$.
Hence $C$ is isomorphic to the curve $y^2=x^{10}+Ax^5+1$ for some $A\in k$ by~\cite[Theorem~2.1.5 and Table~1]{KudoNakagawaTakagi2023}; see also~\cite[Theorem~2.2.1 and Table~1]{OhashiKudo2024}.
We factor $x^{10}+Ax^5+1=(x^5-a)(x^5-b)$ with $a,b\in k$.
Since $ab=1$ and $C$ has genus four, $a$ and $b$ are nonzero and distinct.
We choose $c\in k$ with $c^5=a$.
Replacing $x$ by $cx$ and $y$ by $ay$, we obtain $C\simeq C_{5,\lambda}$ with $\lambda=b/a\ne0,1$.
Theorem A with $r=5$ gives $p\equiv\pm1\pmod{10}$, a contradiction.
This proves Conjecture~1(3) of Ohashi and Kudo~\cite{OhashiKudo2024}.
\end{proof}

\begin{corollary}\label{cor:parameter-field}
Let $r\ge3$, $p\nmid r$, and $\lambda\in S_{r,p}$.
Then $\lambda$ is an $r$th power in $\F_{p^2}^\times$.
\end{corollary}

\begin{proof}
Let $M$, $Q$, and $\pi_\iota$ be as in Lemma~\ref{lem:rational-fixed-fibers}.
The points of $Q$ corresponding to $x=0,\infty$ are $\F_q$-rational by that lemma.
The branch points of $\pi_\iota$, that is, the images of the Weierstrass points of $M$ under $\pi_\iota$, are $\F_q$-rational by Lemma~\ref{lem:weierstrass-rational}.
Let $\alpha_0$ be a root of $x^r-1$; the point of $Q$ corresponding to $x=\alpha_0$ is a branch point of $\pi_\iota$.
We choose the coordinate on $Q\simeq\Pp^1_{\F_q}$ taking the values $0,\infty,1$ at these three points.
Over $k$, this coordinate is $x/\alpha_0$, since an automorphism of $\Pp^1_k$ fixing three points is the identity.
Replacing $x$ by $\alpha_0x$ leaves~\eqref{eq:family} unchanged, because $\alpha_0^r=1$, so we denote $x/\alpha_0$ by $x$.
All branch points are $\F_q$-rational, so every root $\alpha$ of $x^r-\lambda$ lies in $\F_q=\F_{p^2}$, and $\lambda=\alpha^r$.
\end{proof}

\section{Lower bounds on the characteristic}\label{sec:cartier}

\subsection{The coefficients $H_j$ and superspeciality}

For the family~\eqref{eq:family}, the coefficients $c_b$ are the coefficients of a single polynomial of degree $p-1$ in $z=x^r$ (cf.~\cite[Propositions~2.1.3 and~3.3.2]{OhashiKudo2024}).
Novoselov treated the family $y^2=x^{2r}-2\rho x^r+1$, which is isomorphic to~\eqref{eq:family} over $k$, and described the shape of the Cartier--Manin matrix for every prime $p$ with $p\nmid r$~\cite[Theorem~9]{Novoselov2017}.
Let $\lambda$ and $z$ be indeterminates over $\F_p$ and define $H_j(\lambda)\in\F_p[\lambda]$ by
\begin{equation}\label{eq:coeff}
 H(z)=\bigl((z-1)(z-\lambda)\bigr)^n=\sum_{j=0}^{p-1}H_j(\lambda)z^j,
\end{equation}
and let $H_{-1}=H_p=0$.
By abuse of notation, for $\lambda\in k$ we also denote by $H_j(\lambda)$ the value of $H_j$ at $\lambda$.

\begin{lemma}\label{lem:coefficient-criterion}
Let $r\ge3$ with $p\nmid r$, let $\lambda\in k\setminus\{0,1\}$, and let $s$ be a positive integer.
\begin{enumerate}[label=\textup{(\alph*)}]
\item If $p=rs+1$, then $C_{r,\lambda}$ is superspecial if and only if
\[
 H_{si}(\lambda)=0\quad(1\le i\le r-1).
\]
\item If $p=rs-1$, then $C_{r,\lambda}$ is superspecial if and only if
\[
 H_{si-1}(\lambda)=0\quad(1\le i\le r-1).
\]
\end{enumerate}
\end{lemma}

\begin{proof}
Since $f_\lambda(x)^n=H(x^r)$, we have $c_{ra}=H_a(\lambda)$ and $c_b=0$ for $r\nmid b$.
Hence $c_{pi-j}$ can be nonzero only if $j\equiv pi\pmod r$.
Since $p\nmid r$, multiplication by $p$ permutes the nonzero residues modulo $r$.
Hence, for $1\le i\le r-1$, there is a unique integer $j_i$ with $1\le j_i\le r-1$ and $j_i\equiv pi\pmod r$, and the map $i\mapsto j_i$ is a bijection of $\{1,\ldots,r-1\}$.
Let $a_i=(pi-j_i)/r$.
Since $pi\ge1$ and $j_i\le r-1$, we have $a_i>-1$; since $pi\le p(r-1)$ and $j_i\ge1$, we have $a_i<p$.
Hence $0\le a_i\le p-1$.
The only entry of the row of $i$ that can be nonzero is $c_{pi-j_i}=c_{ra_i}=H_{a_i}(\lambda)$, so
\[
 \mathcal C(\omega_{j_i})=H_{a_i}(\lambda)^{1/p}\omega_i\quad(1\le i\le r-1),
\]
and by~\eqref{eq:criterion}, the curve $C_{r,\lambda}$ is superspecial if and only if $H_{a_i}(\lambda)=0$ for $1\le i\le r-1$.

If $p=rs+1$, then $pi\equiv i\pmod r$, so $j_i=i$ and $a_i=(pi-i)/r=si$, which gives~(a).
If $p=rs-1$, then $pi\equiv-i\pmod r$, so $j_i=r-i$ and $a_i=(pi-r+i)/r=si-1$, which gives~(b).
In these two cases the matrix of $\mathcal C$ in the basis $(\omega_1,\ldots,\omega_{r-1})$ is
\[
 \begin{pmatrix}
  H_s^{1/p} & & \raisebox{-1.2ex}[0pt][0pt]{\bigzero}\\
  & \ddots & \\
  \raisebox{1.2ex}[0pt][0pt]{\bigzero} & & H_{(r-1)s}^{1/p}
 \end{pmatrix}
 \quad(p=rs+1),\qquad
 \begin{pmatrix}
  \raisebox{-1.2ex}[0pt][0pt]{\bigzero} & & H_{s-1}^{1/p}\\
  & \iddots & \\
  H_{(r-1)s-1}^{1/p} & & \raisebox{1.2ex}[0pt][0pt]{\bigzero}
 \end{pmatrix}
 \quad(p=rs-1),
\]
where $H_j$ denotes $H_j(\lambda)$.
\end{proof}

\subsection{The recurrence satisfied by the coefficients $H_j$}

\begin{lemma}\label{lem:H-properties}
Let $\lambda\in k^\times$, and denote $H_j(\lambda)$ simply by $H_j$.
\begin{enumerate}[label=\textup{(\alph*)}]
\item For $0\le j\le p-1$,
\begin{equation}\label{eq:coefficient-recurrence}
 2\lambda(j+1)H_{j+1}=(2j+1)(1+\lambda)H_j-2jH_{j-1}.
\end{equation}
\item No two consecutive terms of the sequence $H_{-1},H_0,H_1,\ldots,H_p$ are both zero.
\end{enumerate}
\end{lemma}

\begin{proof}
(a) By definition, $H(z)=\bigl(z^2-(1+\lambda)z+\lambda\bigr)^n$.
Differentiating with respect to $z$, we obtain
\[
 \bigl(z^2-(1+\lambda)z+\lambda\bigr)H'(z)=n\bigl(2z-(1+\lambda)\bigr)H(z).
\]
We multiply both sides by $2$ and use $2n=p-1=-1$ in $k$.
Comparing the coefficients of $z^j$ gives
\[
 2(j-1)H_{j-1}-2(1+\lambda)jH_j+2\lambda(j+1)H_{j+1}=(1+\lambda)H_j-2H_{j-1},
\]
which is~\eqref{eq:coefficient-recurrence}.

(b) We have $H_0=\lambda^n\ne0$ and $H_{p-1}=1\ne0$.
Suppose that $H_j=H_{j+1}=0$ for some $j$.
Then $1\le j\le p-3$, and~\eqref{eq:coefficient-recurrence} gives $2jH_{j-1}=0$, so $H_{j-1}=0$.
Repeating this argument, we obtain $H_{j-2}=\cdots=H_0=0$, which contradicts $H_0\ne0$.
Hence no two consecutive terms of the sequence are both zero.
\end{proof}

\subsection{Pairs of zeros at distance $s$}

In this subsection, fix $\lambda\in k\setminus\{0,1,-1\}$ and denote $H_j(\lambda)$ simply by $H_j$.

\begin{lemma}\label{lem:block-independence}
Let $s$ be an integer with $2\le s<p$, and let
\[
 N_s=\#\{a\in\mathbb Z:-1\le a\le p-s,\ H_a=H_{a+s}=0\}.
\]
Then $N_s\le s-1$.
If moreover $\lambda^s=1$, then $s\ge3$ and $N_s\le s-3$.
\end{lemma}

\begin{proof}
Let $m=s-1$.
If $H_a=H_{a+s}=0$, then the equations~\eqref{eq:coefficient-recurrence} at the indices $a+1,\ldots,a+m$ involve only $H_{a+1},\ldots,H_{a+m}$, and they form a system of $m$ linear equations in these $m$ unknowns.
We take the matrix of this system and replace the starting index $a+1$ by a variable $t$.
That is, let $T_m(t)$ be the tridiagonal $m\times m$ matrix over $k[t]$, indexed by $0\le j\le m-1$, with entries
\[
 \begin{aligned}
 T_{j,j}&=-(2t+2j+1)(1+\lambda)&&(0\le j\le m-1),\\
 T_{j,j+1}&=2\lambda(t+j+1),\quad T_{j+1,j}=2(t+j+1)&&(0\le j\le m-2),
 \end{aligned}
\]
and all other entries zero; that is,
\[
 T_m(t)=
 \begin{pmatrix}
  -(2t+1)(1+\lambda) & 2\lambda(t+1) & & \raisebox{-1.6ex}[0pt][0pt]{\bigzero}\\
  2(t+1) & -(2t+3)(1+\lambda) & \ddots & \\
  & \ddots & \ddots & 2\lambda(t+m-1)\\
  \raisebox{1.6ex}[0pt][0pt]{\bigzero} & & 2(t+m-1) & -(2t+2m-1)(1+\lambda)
 \end{pmatrix}.
\]
For $1\le h\le m$, let $T_h(t)$ be the submatrix formed by the first $h$ rows and the first $h$ columns of $T_m(t)$, and let $\Delta_h(t)=\det T_h(t)$.
We also let $\Delta_0(t)=1$.
Since the entries are of degree at most one in $t$, we have $\deg\Delta_m\le m$.

First, we bound $N_s$ by the number of roots of $\Delta_m$.
If $H_a=H_{a+s}=0$, then
\[
 T_m(a+1)\,{}^t(H_{a+1},\ldots,H_{a+m})=0.
\]
The vector is nonzero by Lemma~\ref{lem:H-properties}(b), so $\Delta_m(a+1)=0$.
For each such $a$, we have $0\le a+1\le p-1$, so these integers $a+1$ are distinct in $k$.
Hence $N_s$ is at most the number of roots of $\Delta_m$ in $\F_p$.

Next, we show that the polynomial $\Delta_m$ is not zero.
For this purpose, we compute $\Delta_m(0)$ and $\Delta_m(-1)$ and show that at least one of these two values is nonzero.
We begin with the formula
\begin{equation}\label{eq:delta-zero}
 \Delta_h(0)=(-2\lambda)^hh!\,\frac{H_h}{H_0}\qquad(0\le h\le m).
\end{equation}
For $h=0$, both sides are equal to $1$.
Let $1\le h\le m$.
The equations~\eqref{eq:coefficient-recurrence} for $j=0,1,\ldots,h-1$ are equivalent to
\[
 T_h(0)\,{}^t(H_0,H_1,\ldots,H_{h-1})={}^t(0,\ldots,0,-2\lambda hH_h).
\]
The determinant is multilinear in the columns.
Hence $H_0\,\Delta_h(0)$ is the determinant of the matrix obtained from $T_h(0)$ by replacing the first column with the right-hand side, whether or not $\Delta_h(0)$ is zero.
Expanding this determinant along the first column leaves a lower triangular matrix with diagonal entries $2\lambda\cdot1,2\lambda\cdot2,\ldots,2\lambda(h-1)$, so
\[
 \begin{aligned}
 H_0\,\Delta_h(0)&=\det
 \begin{pmatrix}
  0 & 2\lambda\cdot1 & & \raisebox{-1.2ex}[0pt][0pt]{\bigzero}\\
  \vdots & * & \ddots & \\
  0 & * & * & 2\lambda(h-1)\\
  -2\lambda hH_h & * & * & *
 \end{pmatrix}\\
 &=(-1)^{h-1}(-2\lambda hH_h)\prod_{i=1}^{h-1}2\lambda i
 =(-2\lambda)^hh!\,H_h.
 \end{aligned}
\]
This proves~\eqref{eq:delta-zero}.

At $t=-1$, the entries $T_{0,1}=2\lambda(t+1)$ and $T_{1,0}=2(t+1)$ are zero, and $T_{j,j}(-1)=T_{j-1,j-1}(0)$ for $j\ge1$.
Hence
\[
 T_m(-1)=
 \begin{pmatrix}
  1+\lambda & 0\\
  0 & T_{m-1}(0)
 \end{pmatrix},
 \qquad\text{and therefore}\qquad
 \Delta_m(-1)=(1+\lambda)\Delta_{m-1}(0).
\]
By Lemma~\ref{lem:H-properties}(b), $H_m$ and $H_{m-1}$ are not both zero.
Recall that $\lambda\ne0,-1$ and $m<p$.
If $H_m\ne0$, then $\Delta_m(0)\ne0$ by~\eqref{eq:delta-zero}.
If $H_m=0$, then $H_{m-1}\ne0$, so $\Delta_{m-1}(0)\ne0$ and $\Delta_m(-1)\ne0$.
In both cases $\Delta_m\ne0$, and therefore $N_s\le\deg\Delta_m\le m=s-1$.

Finally, we use the leading coefficient and a symmetry of $\Delta_m$.
Expanding $\Delta_h(t)$ along the last row gives, for $2\le h\le m$,
\[
 \Delta_h(t)=-(2t+2h-1)(1+\lambda)\Delta_{h-1}(t)-4\lambda(t+h-1)^2\Delta_{h-2}(t).
\]
Hence the coefficient $L_h$ of $t^h$ in $\Delta_h$ satisfies $L_0=1$, $L_1=-2(1+\lambda)$, and $L_h=-2(1+\lambda)L_{h-1}-4\lambda L_{h-2}$ for $h\ge2$.
The characteristic equation of this recurrence has the roots $-2$ and $-2\lambda$, and solving the recurrence gives
\[
 L_m=(-2)^m\frac{\lambda^{m+1}-1}{\lambda-1}=(-2)^m\frac{\lambda^s-1}{\lambda-1}.
\]
Reversing the order of both the rows and the columns of a square matrix does not change its determinant.
Hence
\[
 \Delta_m(-t-m)=\det\bigl(T_{m-1-i,m-1-j}(-t-m)\bigr)_{0\le i,j\le m-1}.
\]
The entries of this matrix are
\[
 \begin{aligned}
 T_{m-1-j,m-1-j}(-t-m)&=(2t+2j+1)(1+\lambda)=-T_{j,j}(t)&&(0\le j\le m-1),\\
 T_{m-1-j,m-2-j}(-t-m)&=-2(t+j+1)=-T_{j+1,j}(t)&&(0\le j\le m-2),\\
 T_{m-2-j,m-1-j}(-t-m)&=-2\lambda(t+j+1)=-T_{j,j+1}(t)&&(0\le j\le m-2).
 \end{aligned}
\]
so the $(i,j)$ entry of this matrix is $-T_{j,i}(t)$ for all $i$ and $j$.
A square matrix and its transpose have the same determinant.
Therefore
\[
 \Delta_m(-t-m)=\det\bigl(-T_{j,i}(t)\bigr)_{0\le i,j\le m-1}=(-1)^m\Delta_m(t).
\]
Since $p$ is assumed to be odd, $u\mapsto\Delta_m(u-m/2)$ is an even or odd polynomial depending on whether $m$ is even or odd; as $\Delta_m\ne0$, the degree of $\Delta_m$ is congruent to $m$ modulo $2$.
Suppose that $\lambda^s=1$.
Since $\lambda\ne1,-1$, we have $s\ge3$.
Moreover $L_m=0$, so $\deg\Delta_m\le m-1$ and therefore $\deg\Delta_m\le m-2=s-3$.
Since $N_s$ is at most the number of roots of $\Delta_m$, we conclude that $N_s\le\deg\Delta_m\le s-3$.
\end{proof}

\subsection{Proof of Theorem B}

\begin{proof}[Proof of Theorem B]
Let $\lambda\in S_{r,p}\setminus\{-1\}$, and let $s$ be the positive integer with $p=rs\pm1$.
By assumption, $p\equiv\pm1\pmod{2r}$; since $r\ge3$, the sign in this congruence agrees with the sign in $p=rs\pm1$, so $2r\mid rs$. Hence $s$ is even and $2\le s<p$.
If $p=rs+1$, Lemma~\ref{lem:coefficient-criterion}(a) gives zeros at $s,2s,\ldots,(r-1)s$; the $r-2$ pairs at distance $s$ start at $s,\ldots,(r-2)s\le p-s$, so $N_s\ge r-2$.
If $p=rs-1$, the zeros at $s-1,\ldots,(r-1)s-1$ given by Lemma~\ref{lem:coefficient-criterion}(b), together with $H_{-1}=H_p=0$, give zeros at the indices
\[
 -1,\ s-1,\ 2s-1,\ \ldots,\ (r-1)s-1,\ p=rs-1.
\]
The last pair starts at $(r-1)s-1=p-s$, so $N_s\ge r$.

Lemma~\ref{lem:block-independence} gives $N_s\le s-1$.
Hence $s\ge r-1$ if $p=rs+1$, and $s\ge r+1$ if $p=rs-1$.
Since $s$ is even, these inequalities become $s\ge r$ and $s\ge r+2$, respectively, when $r$ is even.
Therefore, if $p=rs+1$, then
\[
 p=rs+1\ge
 \begin{cases}
  r(r-1)+1=B_1(r),&r\text{ odd},\\
  r^2+1=B_1(r),&r\text{ even}.
 \end{cases}
\]
If $p=rs-1$, then
\[
 p=rs-1\ge
 \begin{cases}
  r(r+1)-1=B_{-1}(r),&r\text{ odd},\\
  r(r+2)-1=B_{-1}(r),&r\text{ even}.
 \end{cases}
\]
This proves Theorem B.
\end{proof}

\begin{remark}\label{rem:negative-bound}
The two values $H_{-1}$ and $H_p$, which are defined to be zero, give two more pairs in the class $p\equiv-1\pmod{2r}$.
Hence the lower bound on $s$ in the proof of Theorem B increases by $2$, and the lower bound on $rs$ increases by $2r$.
Since $p=rs+1$ in one class and $p=rs-1$ in the other, we obtain $B_{-1}(r)-B_1(r)=2r-2=2g$ for every $r$.
\end{remark}

\begin{corollary}\label{cor:root-unity-bound}
Let $r\ge3$, let $p=rs\pm1$ with a positive integer $s$, and let $\lambda\in S_{r,p}\setminus\{-1\}$. In each statement below, the upper and lower signs correspond to the sign in $p=rs\pm1$.
\begin{enumerate}[label=\textup{(\roman*)}]
\item If $\lambda^s=1$, then $p\ge B_{\pm1}(r)+2r$.
\item If $r$ is odd and $\lambda^{p\mp1}=1$, then $\lambda^s=1$, and hence $p\ge B_{\pm1}(r)+2r$.
\end{enumerate}
\end{corollary}

\begin{proof}
(i) Suppose that $\lambda^s=1$.
By Theorem A, $p\equiv\pm1\pmod{2r}$, so $s$ is even and $2\le s<p$, as in the proof of Theorem B.
Lemma~\ref{lem:block-independence} gives $N_s\le s-3$.

If $p=rs+1$, then $N_s\ge r-2$ by the proof of Theorem B, so $s\ge r+1$.
Since $s$ is even, $s\ge r+2$ when $r$ is even.
Hence
\[
 p=rs+1\ge
 \begin{cases}
  r(r+1)+1=B_1(r)+2r,&r\text{ odd},\\
  r(r+2)+1=B_1(r)+2r,&r\text{ even}.
 \end{cases}
\]
If $p=rs-1$, then $N_s\ge r$ by the proof of Theorem B, so $s\ge r+3$.
Since $s$ is even, $s\ge r+4$ when $r$ is even.
Hence
\[
 p=rs-1\ge
 \begin{cases}
  r(r+3)-1=B_{-1}(r)+2r,&r\text{ odd},\\
  r(r+4)-1=B_{-1}(r)+2r,&r\text{ even}.
 \end{cases}
\]
This proves~(i).

(ii) Suppose that $r$ is odd and $\lambda^{p\mp1}=1$.
Since $p\mp1=rs$, we have $\lambda^{rs}=1$.
By Corollary~\ref{cor:parameter-field}, $\lambda=\alpha^r$ with $\alpha\in\F_{p^2}^\times$, so $\lambda^{(p^2-1)/r}=\alpha^{p^2-1}=1$.
Here $(p^2-1)/r=s(p\pm1)$, so $\lambda^{s(p\pm1)}=1$.
Therefore the order of $\lambda$ divides $\gcd\bigl(rs,s(p\pm1)\bigr)=s\gcd(r,p\pm1)$.
Since $p\pm1=rs\pm2$ and $r$ is odd, $\gcd(r,p\pm1)=\gcd(r,2)=1$.
Hence $\lambda^s=1$, and~(i) gives $p\ge B_{\pm1}(r)+2r$.
\end{proof}

For odd $r$, part~(ii) says that if $p\equiv1\pmod{2r}$ and $p<B_1(r)+2r$, then $S_{r,p}\cap\F_p=\varnothing$, and that if $p\equiv-1\pmod{2r}$ and $p<B_{-1}(r)+2r$, then $\lambda^{p+1}\ne1$ for every $\lambda\in S_{r,p}\setminus\{-1\}$.

\begin{corollary}\label{cor:small-classes}
Let $r\ge3$ and $p\nmid r$.
Then $-1\in S_{r,p}$ if and only if $p\equiv-1\pmod{2r}$.
Consequently,
\[
 \begin{aligned}
 S_{r,p}&=\varnothing&&\text{if } p\equiv1\pmod{2r}\text{ and } p<B_1(r),\\
 S_{r,p}&=\{-1\}&&\text{if } p\equiv-1\pmod{2r}\text{ and } p<B_{-1}(r).
 \end{aligned}
\]
\end{corollary}

\begin{proof}
By Theorem A, we may assume $p\equiv\pm1\pmod{2r}$.
We have $f_{-1}(x)^n=(x^{2r}-1)^n=\sum_{a=0}^n(-1)^{n-a}\binom nax^{2ra}$.
If $p=2rv+1$, then $n=rv$ and the diagonal coefficients $c_{(p-1)i}=(-1)^{n-vi}\binom n{vi}$ ($1\le i\le r-1$) are nonzero since $n<p$, so $-1\notin S_{r,p}$ by~\eqref{eq:criterion}.
If $p\equiv-1\pmod{2r}$, then $pi-j\equiv-(i+j)\pmod{2r}$ with $2\le i+j\le2r-2$, so every $c_{pi-j}$ vanishes and $-1\in S_{r,p}$.
The remaining assertions follow from Theorem B.
\end{proof}

\begin{remark}\label{rem:parity}
For $\lambda\in k\setminus\{0,1\}$ and $\kappa\in k$ with $\kappa^r=\lambda$, the map $(x,y)\mapsto(\kappa x,\lambda y)$ is an isomorphism $C_{r,\lambda^{-1}}\to C_{r,\lambda}$.
Hence, if $\lambda\in S_{r,p}$, then $\lambda^{-1}\in S_{r,p}$.
The only element of $k\setminus\{0,1\}$ that equals its own inverse is $-1$.
Moreover, $S_{r,p}$ is finite, since $S_{r,p}\subset\F_{p^2}$ by Corollary~\ref{cor:parameter-field}.
Therefore Corollary~\ref{cor:small-classes} shows that $\#S_{r,p}$ is odd if and only if $p\equiv-1\pmod{2r}$.
For the parity in the case $r=5$, see also~\cite[Theorem~3.3.5]{OhashiKudo2024}.
\end{remark}

\begin{remark}
The curve $C_{r,-1}$ is $y^2=x^{2r}-1$.
If $p\equiv-1\pmod{2r}$, then $4r$ divides $p^2-1$, so there are $a,b\in\F_{p^2}$ with $a^{2r}=-1$ and $b^2=-1$.
The map $(x,y)\mapsto(ax,by)$ is an isomorphism over $\F_{p^2}$ from the curve $y^2=x^{2r}+1$ to the curve $y^2=x^{2r}-1$, and Tafazolian proved that the curve $y^2=x^{2r}+1$ is maximal over $\F_{p^2}$ for such $p$~\cite[Theorem~1]{Tafazolian2012}.
When $p=2r-1=2g+1$, Corollary~\ref{cor:small-classes} gives $S_{r,p}=\{-1\}$, which agrees with the uniqueness result of Valentini~\cite[Theorem~1]{Valentini1995}.
\end{remark}

\section{Examples}\label{sec:examples}

We use the notation of Section~\ref{sec:cartier}.

Let $p=rs\pm1$ with a positive integer $s$, and let $D_{r,p}(\lambda)\in\F_p[\lambda]$ be the monic greatest common divisor of the polynomials $H_{si}(\lambda)$ $(1\le i\le r-1)$ if $p=rs+1$, and of the polynomials $H_{si-1}(\lambda)$ $(1\le i\le r-1)$ if $p=rs-1$.
By Lemma~\ref{lem:coefficient-criterion}, $S_{r,p}$ is the set of roots of $D_{r,p}$ in $k\setminus\{0,1\}$.
For $r=4$ and $p=4s+1$, the polynomial $D_{4,p}$ is the polynomial $D_p$ of~\cite{Morita2026}.

Suppose that $B_{\pm1}(r)$ is a prime, and let $p=B_{\pm1}(r)$.
If $S_{r,p}\setminus\{-1\}\ne\varnothing$, then equality holds in the inequality of Theorem~B, and the bound $B_{\pm1}(r)$ is said to be attained.
If $S_{r,p}\setminus\{-1\}=\varnothing$, the bound $B_{\pm1}(r)$ is said not to be attained; in this case every prime in the same congruence class modulo $2r$ with $S_{r,p}\setminus\{-1\}\ne\varnothing$ is larger than $B_{\pm1}(r)$.

\begin{example}[$r=6$, $p=19$]\label{ex:r6p19}
Let $r=6$ and $p=19$.
Then $p=6\cdot3+1\equiv1\pmod6$, but $p\equiv7\pmod{12}$, which is neither $1$ nor $-1$ modulo $12$.
Hence Theorem A gives $S_{6,19}=\varnothing$.
Superspecial hyperelliptic curves of genus five do exist in characteristic $19$~\cite[Theorem~1.5(2)]{Ohashi2026}, but not in this family.
\end{example}

\begin{example}[$r=6$, $p=13$]\label{ex:r6p13}
Let $r=6$ and $p=13$, so $g=5$ and $p\equiv1\pmod{12}$.
Ekedahl's bound $p\ge2g+1=11$ and the congruence of Theorem A are both satisfied, but $p<B_1(6)=37$, so $S_{6,13}=\varnothing$ by Corollary~\ref{cor:small-classes}.
Here $s=2$, and an element of $S_{6,13}\setminus\{-1\}$ would force $N_2\ge4$ (see the proof of Theorem B), whereas Lemma~\ref{lem:block-independence} gives $N_2\le1$.
Nonexistence in genus five and characteristic $13$ is known in general~\cite[Theorem~1.5(1)]{Ohashi2026}.
\end{example}

\begin{example}[$r=3$]\label{ex:r3}
Let $p=7=3\cdot2+1$, so $s=2$.
In $\F_7[\lambda]$, we have $H_2=3\lambda(\lambda^2+3\lambda+1)$ and $H_4=3(\lambda^2+3\lambda+1)$, so $D_{3,7}=\lambda^2+3\lambda+1$.
By Remark~\ref{rem:parity}, the two roots are inverse to each other; indeed, $\lambda^2D_{3,7}(1/\lambda)=D_{3,7}(\lambda)$.
By Corollary~\ref{cor:small-classes}, $-1$ is not a root, since $p\equiv1\pmod6$.
The discriminant $5$ of $D_{3,7}$ is a nonsquare in $\F_7$, so $S_{3,7}$ consists of two elements of $\F_{49}\setminus\F_7$; these two elements are cubes in $\F_{49}^\times$ by Corollary~\ref{cor:parameter-field}.
By Corollary~\ref{cor:root-unity-bound}(ii), no root lies in $\F_7$, since $7<B_1(3)+6$; this agrees with the computation above.
Since $-1\notin S_{3,7}$ and $S_{3,7}\ne\varnothing$, we have $S_{3,7}\setminus\{-1\}\ne\varnothing$.
Since $7=B_1(3)$, the bound $B_1(3)$ is attained.

Let $p=11=3\cdot4-1$, so $s=4$.
In $\F_{11}[\lambda]$, the polynomials $H_3$ and $H_7$ have the greatest common divisor $D_{3,11}=(\lambda+1)(\lambda-3)(\lambda-4)$.
Hence $S_{3,11}=\{-1,3,4\}$, so $S_{3,11}\setminus\{-1\}=\{3,4\}\ne\varnothing$.
Since $11=B_{-1}(3)$, the bound $B_{-1}(3)$ is attained.
By Corollary~\ref{cor:small-classes}, $-1$ is a root, since $p\equiv-1\pmod6$.
By Remark~\ref{rem:parity}, the other two roots are inverse to each other; indeed, $3\cdot4=12\equiv1\pmod{11}$.
Since $11<B_{-1}(3)+6$, Corollary~\ref{cor:root-unity-bound}(ii) gives $3^{12}\ne1$ and $4^{12}\ne1$ in $\F_{11}$; indeed, $3^{12}=3^2=9$ and $4^{12}=4^2=5$.
\end{example}

\begin{example}[$r=4$, $p\equiv1\pmod8$]\label{ex:r4}
Let $p=17=4\cdot4+1$, so $s=4$.
In $\F_{17}[\lambda]$, the polynomials $H_4$, $H_8$, and $H_{12}$ have the greatest common divisor $D_{4,17}=\lambda^2-3\lambda+1$.
By Remark~\ref{rem:parity}, the two roots are inverse to each other; indeed, $\lambda^2D_{4,17}(1/\lambda)=D_{4,17}(\lambda)$.
By Corollary~\ref{cor:small-classes}, $-1$ is not a root, since $p\equiv1\pmod8$.
The discriminant $5$ of $D_{4,17}$ is a nonsquare in $\F_{17}$, so the two elements of $S_{4,17}$ lie in $\F_{17^2}\setminus\F_{17}$; these two elements are fourth powers in $\F_{17^2}^\times$ by Corollary~\ref{cor:parameter-field}.
Since $17<B_1(4)+8$, both roots satisfy $\lambda^4\ne1$ by Corollary~\ref{cor:root-unity-bound}(i).
Since $-1\notin S_{4,17}$ and $S_{4,17}\ne\varnothing$, we have $S_{4,17}\setminus\{-1\}\ne\varnothing$.
Since $17=B_1(4)$, the bound $B_1(4)$ is attained (see also~\cite[Appendix~A, Table~1]{Morita2026}).
For $p=41$, we have $s=10$ and $D_{4,41}=\lambda^2-\lambda+1$.
Since $(\lambda+1)(\lambda^2-\lambda+1)=\lambda^3+1$, the two elements of $S_{4,41}$ are the primitive sixth roots of unity; these two roots are inverse to each other (Remark~\ref{rem:parity}).
For $p=113$, we have $s=28$ and $D_{4,113}=1$.
Here $113\equiv1\pmod8$ and $113>B_1(4)=17$, so the conditions of Theorems A and B hold; nevertheless $S_{4,113}=\varnothing$.
Thus the necessary conditions in Theorems A and B are not sufficient for $S_{4,p}\ne\varnothing$.
\end{example}

\begin{example}[$r=4$, $p\equiv-1\pmod8$]\label{ex:negative-even}
Let $p=23=B_{-1}(4)=4\cdot6-1$, so $s=6$.
In $\F_{23}[\lambda]$, the polynomials $H_5$, $H_{11}$, and $H_{17}$ have the greatest common divisor $D_{4,23}=\lambda+1$.
Hence $S_{4,23}=\{-1\}$, where the element $-1$ lies in $S_{4,23}$ by Corollary~\ref{cor:small-classes}.
Since $23=B_{-1}(4)$ and $S_{4,23}\setminus\{-1\}=\varnothing$, the bound $B_{-1}(4)$ is not attained.
For $p=31$, we have $s=8$, and the polynomials $H_7$, $H_{15}$, and $H_{23}$ have the greatest common divisor $D_{4,31}=(\lambda+1)(\lambda-14)(\lambda-20)$.
Therefore $S_{4,31}=\{-1,14,20\}$ (see also~\cite[Appendix~A, Table~1]{Morita2026}).
By Remark~\ref{rem:parity}, the roots other than $-1$ are inverse to each other; indeed, $14\cdot20=280\equiv1\pmod{31}$.
\end{example}

\section*{Acknowledgements}

The author thanks Associate Professor Yasuhiro Wakabayashi at The University of Osaka for valuable comments and guidance.


\end{document}